\documentclass[reqno]{amsart}
\usepackage[utf8]{inputenc}
\usepackage{fullpage}
\usepackage{thm-restate}
\usepackage{graphicx} 
\usepackage[dvipsnames,svgnames,table]{xcolor}
\usepackage{enumitem}
\usepackage{amsmath,amssymb,amsthm}
\usepackage{mathtools}
\usepackage[T1]{fontenc}
\usepackage{mathrsfs}
\usepackage[final]{hyperref}
\usepackage[capitalize,nameinlink,noabbrev,nosort]{cleveref}
\hypersetup{
    colorlinks,
    urlcolor = cyan,
    linkcolor = black,
    citecolor = black,
    hypertexnames=false, 
}
\usepackage{tikz}
\usepackage{quiver}
\usetikzlibrary{fit,matrix,positioning}
\usepackage{pdflscape}
\usetikzlibrary{decorations.pathreplacing}
\usepackage[most]{tcolorbox}
\usepackage{lipsum}
\usetikzlibrary{decorations.markings}

\makeatletter
\@ifundefined{newcounteralias}{}{%
  \renewcommand\thmt@autorefsetup{\@xa\def\csname\thmt@envname autorefname\@xa\endcsname\@xa{\thmt@thmname}}%
}
\makeatother

\newtheorem{theorem}{Theorem}[section]
\newtheorem{conjecture}[theorem]{Conjecture}
\newtheorem{problem}[theorem]{Problem}
\newtheorem{lemma}[theorem]{Lemma}
\newtheorem{prop}[theorem]{Proposition}
\newtheorem{corollary}[theorem]{Corollary}
\newtheorem*{theorem*}{Theorem}

\theoremstyle{definition}

\theoremstyle{remark}

\newtheorem{example}[theorem]{Example}

\numberwithin{equation}{section}

\usepackage{booktabs}
\usepackage{mathtools}
\usepackage{graphicx} 
\newcommand{\floor}[1]{\lfloor #1 \rfloor}
\newcommand{\ceil}[1]{\lceil #1 \rceil}

\newcommand{\ssym}{\mathfrak{S}}  
\DeclareMathOperator{\Frob}{Frob}

\newcommand{\C}{\mathbb{C}}

\newcommand{\Z}{\mathbb{Z}}

\renewcommand{\L}{\mathcal L}

\usetikzlibrary{arrows.meta}
\usetikzlibrary{math}

\tikzset{
  vin/.style  = {circle,draw=black,fill=black,inner sep=0pt,minimum size=3.6pt},
  vout/.style = {circle,draw=black,fill=white,line width=.5pt,inner sep=0pt,minimum size=3.6pt},
  ein/.style  = {line width=.9pt},
  eout/.style = {dashed,line width=.5pt,black!50},
}

\newcommand{\stargraph}[3][0.45]{%
  \begin{tikzpicture}[scale=#1,baseline={(0,-.1)}]
    \foreach \i/\vv/\ee in {#3}{\draw[\ee] (0,0) -- ({90+72*(\i-1)}:1);}
    \foreach \i/\vv/\ee in {#3}{%
      \node[\vv] at ({90+72*(\i-1)}:1) {};
      \node[font=\tiny,inner sep=.5pt,text=black!70] at ({90+72*(\i-1)}:1.45) {\i};}
    \node[#2] at (0,0) {};
    \node[font=\tiny,inner sep=.5pt,text=black!70] at (0,-.45) {6};
  \end{tikzpicture}}

\newcommand{\gV}[1][0.45]{\stargraph[#1]{vin} {1/vin/eout,2/vin/eout,3/vout/ein,4/vin/ein,5/vout/eout}}
\newcommand{\gA}{\stargraph{vout}{1/vout/ein,2/vin/eout,3/vout/ein,4/vin/ein,5/vout/eout}}
\newcommand{\gB}{\stargraph{vout}{1/vin/eout,2/vout/ein,3/vout/ein,4/vin/ein,5/vout/eout}}
\newcommand{\gC}{\stargraph{vin} {1/vout/ein,2/vin/eout,3/vin/eout,4/vin/ein,5/vout/eout}}
\newcommand{\gD}{\stargraph{vin} {1/vin/eout,2/vout/ein,3/vin/eout,4/vin/ein,5/vout/eout}}

\DeclareMathOperator{\Span}{span}
\DeclareMathOperator{\Supp}{supp}

\usepackage[colorinlistoftodos]{todonotes}
\DeclareMathSymbol{\shortminus}{\mathbin}{AMSa}{"39}

\author[Hanlon]{Philip Hanlon}
\address[P. Hanlon]{Department of Mathematics, Dartmouth College, USA}
\email{Philip.J.Hanlon@dartmouth.edu}

\author[Moon]{Alex Moon}
\address[A. Moon]{Department of Mathematics, Dartmouth College, USA}
\email{Alexander.J.Moon.GR@dartmouth.edu}

\author[Park]{GaYee Park}
\address[G. Park]{Department of Mathematics, Dartmouth College, USA}
\email{Gayee.Park@dartmouth.edu}

\title{On the Homology of two-step nilpotent Lie algebras indexed by trees}

\usepackage[backend=bibtex,maxbibnames=99]{biblatex}
\begin{document}

\maketitle

\begin{abstract}
    For a simple graph G, the associated 2-step nilpotent Lie algebra has a basis element for every vertex and edge, and the nonzero brackets are those that send a pair of vertices to the edge connecting them. These Lie algebras were introduced by Dani and Mainkar, who showed that they uniquely determine their graph. We examine the Lie algebra homology of the Lie algebras for a tree. First, we introduce a weight decomposition of the homology for any graph. In the case of a spider graph, we show that each part of this decomposition has concentrated homology, and use this to compute the total homology of the chain complex associated to the path graph. Then, we look close at the case of the star graph, using the natural symmetric group action on the leaves to determine the $\ssym_{n-1}$-module structure of the homology.
\end{abstract}


\section{Introduction}\label{sec: intro}
Let $G$ be a graph with $V(G) = \{x_1,\dots, x_n\}$ and $E(G) = \{y_1,\dots, y_m\}$. Define the Lie algebra $\mathcal{L}_G$ by

$$
[x_i,x_j]=
\begin{cases}
y_u &\text{ if the edge $y_u = x_ix_j$},\\
0 &\text{ otherwise.}
\end{cases}
$$

$$[x_i,x_j] = -[x_j,x_i].$$ 

All other brackets are zero. These Lie algebras were introduced by Dani and Mainkar \cite{DaniMainkar}, who noted that they are two-step nilpotent Lie algebras in the sense that $[\mathcal{L},[\mathcal{L},\mathcal{L}]] = 0$. In this paper, we examine the Lie algebra homology of the Lie algebras $\mathcal{L}_G$ for $G$ a tree. 

In Sections \ref{sec: StarSpider} and \ref{sec: Path}, we decompose the homology of spider and path graphs, respectively, according to \textbf{weight}, which is defined as follows: Let $G$ be a simple graph with $V(G) = \{x_1,\ldots, x_n\}$ and $E(G) = \{y_1,\ldots, y_m\}$. For brevity, if the edge $y_u = x_ix_j$ for $i < j$, we say $y_u = y_{ij}$. Implicit is an orientation of the graph, which we typically choose to be the index ordering by vertices. Let $\mathscr{B}$ denote the standard basis of $\bigwedge \mathcal{L}_G$. We define the \textbf{weight function} $w: \mathscr B \to \mathbb C[z_1,\ldots, z_n]$ such that for $b = x_{i_1}\wedge \cdots \wedge x_{i_r} \wedge y_{j_1k_1}\wedge \cdots \wedge y_{j_sk_s}\in \mathscr{B}$, 
\[w(b) = \left(\prod_{\ell=1}^r z_{i_\ell}\right)\left(\prod_{\ell=1}^s z_{j_\ell}z_{k_\ell}\right).\]
We often denote this weight by $\mu$, and say $\mu = z_1^{\mu_1}\cdots z_n^{\mu_n}$. For a simple tensor $v$ and any $v'$ in the support of $\partial v$, it is straightforward that $w(v) = w(v')$. Then weight gives a natural decomposition $C_*(G) = \bigoplus_{\mu} C_*^{\mu}(G)$, where $C_*^\mu(G)$ is the restriction of $C_*(G)$ to tensors of weight $\mu$. We let $H_*^\mu(G)$ denote the homology of $C_*^\mu(G)$. A weight $\mu$ is said to be \textbf{basic} if for all vertices $x_i$, $0 < \mu_i < \deg(x_i) + 1$. In general these inequalities may be weak, but when $\mu_i \in \{0, \deg(x_i) + 1\}$, the vertex $x_i$ is completely ignored by the boundary map, so it may be removed without affecting anything but the indexing of the homology. The basic homology of Aldi, Gabrielsen, Grandini, Harris, and Kelley \cite{AGGHK} is the homology of the complex $\bigoplus_{\mu \text{ basic}} C_*^{\mu}(G)$, and throughout this paper we often restrict to the basic case.

In section \ref{sec: StarSpider}, we consider the case of the star graph, that being the tree with $n$ vertices and $n-1$ edges that join vertex $i$ to $n$ for each $i = 1,2,...,n-1$. We give a decomposition of the chain complex into parts whose homology is concentrated in some rank. Then we consider the case of the spider graph, obtained by taking the star graph and extending the branches by attaching leaves to leaves. We show that the homology of the parts of our decomposition remains concentrated. In section \ref{sec: Path}, we apply this decomposition to the path graph $P_n$ to show that the total dimension of $H_*(\mathcal{L}_{P_n})$ is $2^{n-1}f_{n+1}$ where $f_m$ is the m-th Fibonacci number, for $f_0 = f_1 = 1$. This gives a method for computing the total homology (and, with some work, the Betti numbers) of any granular graph, in particular any spider graph.

For the case of star graph, the symmetric group $\ssym_{n-1}$ acts as a group of automorphisms of $G$, and hence acts on $H_*(\mathcal{L}_G)$. In Section~\ref{sec: star rep}, we compute the graded Frobenius characteristic of $H_*(\mathcal L_G)$, yielding an alternate form of the Betti number generating function $B_{\mathcal L_G}(z)$ of $H_*(\mathcal L_G)$ and reproving the fact that $B_{\mathcal L_G}(1) = \binom{2n}{n}$.

\section{Background}

Let $\mathcal{M}$ be a Lie algebra with (vector space) basis $\{m_1, ..., m_d\}$.  Let $C_r(\mathcal M)$ be the $r-th$ exterior power of $\mathcal M$ and define the map $\partial$ to be the map from $C_r(\mathcal M)$ to $C_{r-1}(\mathcal M)$ given by:

$$\partial_r (x_1 \wedge \dots \wedge x_r) =  
\sum_{i<j} (-1)^{i+j-1}[x_i,x_j]
\wedge x_1 \wedge \dots \wedge \hat{x_i} \wedge \dots \wedge \hat{x_j} \wedge \dots \wedge {x_r}. $$

It is a straightforward consequence of the Jacobi identity that $\partial_{r-1} \circ \partial_{r} = 0$.  And so, the Lie algebra homology is $$H_r (\mathcal{M}) = \ker(\partial_{r}) / \mathrm{im}(\partial_{r+1}).$$

Lie algebra homology (and cohomology, by dualizing) was introduced by \'Elie Cartan as an algebraic means to determine the deRham cohomology of a compact Lie groups.  So the first computations of Lie algebra homology were the semisimple Lie algebras.  

Having computed the homology of semisimple Lie algebras, it was natural to look at nilpotent Lie algebras which are, in some sense, the opposite extreme from semisimple.  In a tour de force contained within his 1961 paper Kostant \cite{kostant} gives an explicit determination of the homology of the nilradical of a parabolic $N$, with coefficients in a finite dimensional $\mathfrak g$-module. 

In 1967, Scheuneman began the systematic study of two-step nilpotent Lie algebras \cite{Scheun}.  He showed that that they enjoy a type of duality and he constructed an isomorphism invariant for two-step nilpotent Lie algebras.  

As noted above, in 2005 Dani and Mainkar introduced a method for constructing a 2-step nilpotent Lie algebra from a simple graph. A considerable amount of work \cite{CGS,GKT,Sigg} has been done on the free two-step nilpotent Lie algebra, its homology and representation theory.

More recently, Aldi, Gabrielsen, Grandini, Harris, and Kelley \cite{ABGGLP} defined basic homology, which they use to compute the homology of the star graph. We use different techniques to extend this result to the $\ssym_{n-1}$-module structure of the homology as well as the full spectrum of the Laplacian operator on $C_*$, the kernel of which is isomorphic to $H_*$. In 2026, Aldi, Bevins, Chatzitheodoridis, Da Silva, Frias, and G\'{o}mez \cite{aldi2026} give the Poincar\'{e} polynomial for the case of the path graph and compute the range of Betti numbers asymptotically.

For a simple tensor $v$ in $\bigwedge \mathcal{L}$, we denote by $\Supp(v)$ the set of basis vectors of $\mathcal{L}$ that make up $v$. In an expression in the exterior algebra, a hat indicates explicit exclusion. For example, saying that a simple tensor is of the form $x_0 \wedge \hat y_1 \wedge x_1 \wedge v$ for some $v$ is saying that $y_1 \not\in \Supp(v)$. When the choice of graph is clear, we may say $C_*$ rather than $C_*(G)$, similarly for $H_*$, $C_*^\mu$, etc.


\section{Granularity of Star and Spider Graphs}\label{sec: StarSpider}

Recall the weight decomposition introduced in Section \ref{sec: intro}. We say a monomial $\mu$ is \textbf{realizable} on $G$ if its fiber along $w$ is nonempty. If $H_*^{\mu}(G)$ is concentrated in some rank for all realizable $\mu$, we say $\L_G$ (or, by abuse of notation, $G$) is \textbf{granular}. If $\mu$ is not realizable, then $C_*^\mu(G)$ is trivial, and concentrated in every rank.

\subsection{Star Graphs}
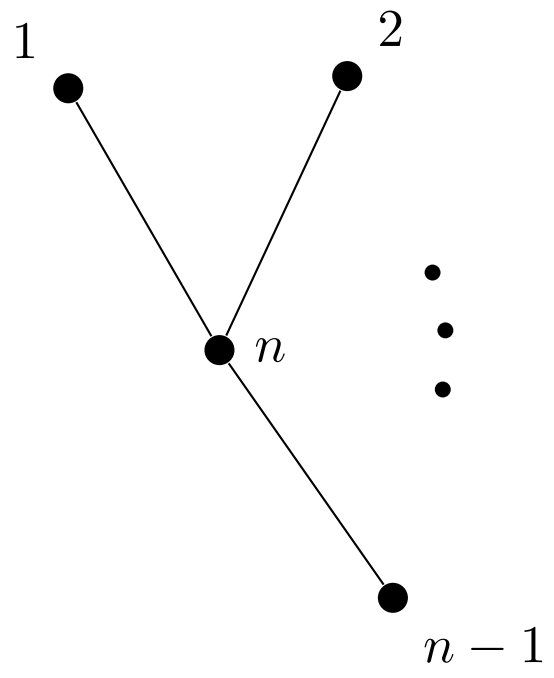
\begin{figure}[h!]\centering
\begin{tikzpicture}[
  dot/.style={circle, fill, inner sep=2pt},
]

\node[dot, label=right: $n$] (c) at (0,0) {};

\node[dot, label=above left:$1$]  (v1) at (120:2) {};
\node[dot, label=above right:$2$] (v2) at (65:2)  {};
\node[dot, label=below right:$n-1$] (vn) at (-55:2) {};

\draw (c) -- (v1);
\draw (c) -- (v2);
\draw (c) -- (vn);

\foreach \a in {20, 5, -10}
  \fill (\a:1.5) circle (1.5pt);

\end{tikzpicture}  \caption{The star graph on $n$ vertices.}
\end{figure}

Let $G$ be the star graph. Let $\mathcal{L}$ be the corresponding $2$-step nilpotent Lie algebra:
$$\mathcal{L}_G = \langle x_1,\dots, x_n,y_1,\dots, y_{n-1}\rangle$$
with nonzero brackets $[x_i,x_n] = y_i$ for $1\leq i\leq n-1$.
Note that for the case of star graph, the realizable monomials $\mu = z_1^{\mu_1}\dots z_n^{\mu_n}$ have $\mu_i \in \{0,1,2\}$ for $i\in \{1,\dots,n-1\}$ and $\mu_n \in \{0,\dots,n\}$. 

\begin{theorem}\label{lem: star concentration}
    Every star graph $G$ is granular.
\end{theorem}

\begin{proof}
    We prove this by induction on $n$. In the base case $n=2$, all possible $\mu$'s are $(0,0), (0,1), (1,0), (1,1), (2,1), (1,2)$, and $(2,2)$. For all of these cases except for $\mu = (1,1)$, we can see that $\mu$ is realizable by $v\in C_d^{\mu}$ of a unique $d$, so $H_{*}^{\mu}$ is concentrated on such rank $d$. For $\mu = (1,1)$ we have $C_1^{(1,1)} = \langle y_1 \rangle$, and $C_2^{(1,1)} = \langle x_1\wedge x_2\rangle$. In this case, the chain complex forms an exact sequence, and has no nontrivial homology.

    Assume the result is true for all $\mu' = (\mu'_1,\dots, \mu'_L)$ and with $L< n$. Consider the complex $C_d^{\mu}$ for $\mu = (\mu_1,\dots, \mu_n)$.

    \begin{itemize}
        \item $\mu_1 = 0$. Then $C_*^{\mu}(G)$ can be seen as $C_*^{\mu}(G')$, where $G' = G \setminus x_1$. Then $H_*^\mu(G) \cong H_*^\mu(G')$, which is concentrated by induction.
        
        \item $\mu_1=1$, $\mu_n=n$. In this case, we can write $C_d^{\mu} = y_1 \wedge C_{d-1}^{\mu'}$, where $\mu' = \mu/z_1z_n$. Then by induction, $H_*^\mu$ is concentrated in rank one higher than that of $H_*^{\mu'}$

        \item $\mu_1 = 2$. In this case, we can write $C_d^{\mu} = x_1\wedge y_1 \wedge C_{d-2}^{\mu'}$, where $\mu' = \mu/z_1^2z_n$. By a similar argument as above, $H_*^\mu(G)$ is concentrated in rank 2 higher than $H_*^{\mu'}(G')$, where $G' = G \setminus x_1$.

    \item $\mu_1 = 1$, $\mu_n <n$. Note that if $\mu_i = 0$, then neither $x_i$ nor $y_i$ can appear in the tensor, and if $\mu_i = 2$, then both $x_i$ and $y_i$ must appear in the tensor. By symmetry, we reduce $\mu$ to the case where where $\mu_i = 1$ for all $i < n$.  In particular, let $N$ be the number of $\mu_i$'s such that $\mu_i = 2$ and let $S = \{i\in 1,\dots, n-1 \,|\, \mu_i =1\}$. Then we can consider $C_d^{\mu'}$ where $\mu' = z_n^{\mu_n'} \cdot \prod_{j\in S} z_j^{\mu_j}$, where $\mu_n' = \mu_n - N$. 
    
    Note that if $\mu_n <N$, then $\mu$ is not realizable. So we only consider the case where $\mu_n\geq N$. Also note that $\mu'$ is not realizable by any $v\in C_d^{\mu'}$ unless $d$ is either $|S|$ (when $x_n \not\in \Supp(v)$) or $|S|+1$ (when $x_n \in \Supp(v)$). Then to show that the homology is concentrated, it suffices to show that the nontrivial boundary map $\partial$ has full rank.

    If $d = |S|$, then $C_d^{\mu'}= \langle (\bigwedge_jx_j)\wedge (\bigwedge_ky_k)\rangle$, where there are $\mu_n'$ many $y_k$'s and $|S|-\mu'_n$ many $x_j$'s. The $\dim(C_d^{\mu'})$ is given by $\binom{|S|}{\mu_n'}$.

    If $d = |S|+1$, then $C_d^{\mu'} = \langle x_i\wedge x_n\wedge(\bigwedge_j x_j) \wedge (\bigwedge_k y_k)\rangle$, where there are $\mu_n'-1$ many $y_k$'s and $|S| -\mu_n'$ many $x_j$'s. The $\dim(C_d^{\mu'})$ is given by $\binom{|S|}{\mu_n'-1}$.

The matrix $M$ for the only nonzero $\partial$ is $\binom{|S|}{\mu'_n} \times \binom{|S|}{\mu'_n-1}$. By taking the canonical ordering of a simple tensor in the exterior algebra to be simply index order (for example $x_1 \wedge y_2 \wedge y_3 \wedge \cdots \wedge x_{n-2} \wedge y_{n-1} \wedge x_n$), we get that $M$ is a $0/1$ matrix. By thinking of each row and column as corresponding to subsets $U$ and $V$, respectively, there is a $1$ in position $(U, V)$ if and only if $U \supseteq V$. A concise result of Gottlieb \cite[Corollary 2]{gottlieb1966certain} from 1966 shows that this type of indicator matrix for set containment has full rank. This shows the desired concentration. 

\end{itemize}
\end{proof}
\subsection{Spider Graphs}

\begin{figure}[h]\centering
\begin{tikzpicture}[
  v/.style={circle, fill=black, inner sep=1.8pt},
  every path/.style={line width=0.9pt, line cap=round}
]

\newcommand{\legtwo}[1]{%
  \draw (0,0) -- ++(#1:1.3) node[v] {} -- ++({#1-65}:1.3) node[v] {};
}

\newcommand{\legthree}[1]{%
  \draw (0,0) -- ++(#1:1.2) node[v] {} -- ++({#1-55}:1.2) node[v] {}
        -- ++({#1-100}:1.2) node[v] {};
}

\legtwo{80}
\legthree{48}
\legtwo{18}
\legthree{-12}

\begin{scope}[xscale=-1]
  \legthree{80}
  \legtwo{48}
  \legthree{18}
  \legtwo{-12}
\end{scope}

\node[v] at (0,0) {};

\end{tikzpicture}\caption{A spider graph}
\end{figure}
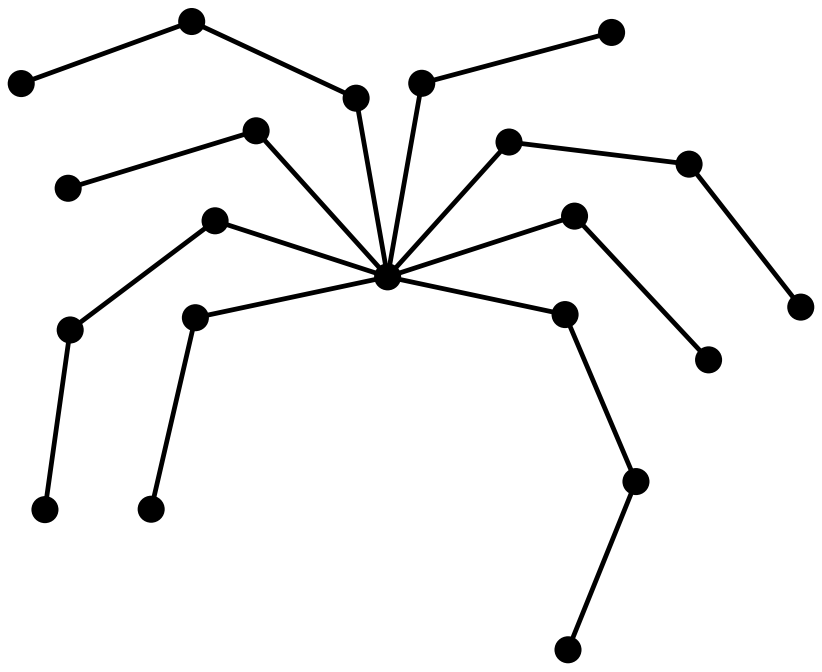


A \textbf{spider graph} is a tree with at most one vertex of degree $> 2$. Equivalently, a spider graph is the result of some iterative edge subdivision of a star graph.

\begin{theorem}\label{thm: concentrated homology}
    Spider graphs are granular.
\end{theorem}

We will use Theorem \ref{thm: concentrated homology} to prove results about the path graph. To prove Theorem \ref{thm: concentrated homology}, we use the star graph as a base case in Theorem \ref{lem: star concentration}, then prove in Lemma \ref{lem: concentrated induction} that attaching a leaf to a leaf preserves granularity. 

\begin{lemma}\label{lem: concentrated induction}
    Let $G''$ be a graph on vertex set $\{x_2, \ldots, x_n\}$. Let $G' = G'' \cup x_1$ be $G''$ with a leaf $x_1$ attached at $x_2$ along an edge $y_1$, and let $G = G' \cup x_0$ be $G'$ with a leaf $x_0$ attached at $x_1$ along an edge $y_0$. If $G'$ and $G''$ are both granular, then $G$ is granular.
\end{lemma}

\begin{proof}
    The case where $\mu_0 \in \{0, 2\}$ is straightforward, as in this (non-basic) case, $x_0$ is not involved at all in the computation of homology. In the former case, $H_*^\mu(G) = H_*^\mu(G')$, and in the latter case, $H_*^{\mu}(G) = H_*^{\mu/z_0^2z_1}(G')$, and concentration follows immediately.

    For the case $\mu_0 = 1$, we compute a spectral sequence. For a simple tensor $v \in \bigwedge \L_G$, let $f(v) = \#\{x_0 \in \Supp(v)\}$. Certainly for any $v$, a summand $v'$ of $\partial v$ has $f(v') \in \{f(v), f(v) - 1\} \cap \{0, 1\}$. Then let $\partial_0$ be the part of $\partial$ that preserves $f$ (i.e. may not perform $x_0 \wedge x_1 \mapsto y_0$), and let $\partial_1$ be the part of $\partial$ that decreases $f$ (i.e. may only perform $x_0 \wedge x_1 \mapsto y_0$). Let $E_*^{i, \mu}$ be the $i$th term in the spectral sequence. Because $\partial_0$ may not bracket $x_0$ and $x_1$, $E_*^{1, \mu} = H_*(G, \partial^0)$ may be decomposed along $y_0$, with one summand for the case where $y_0$ is included and one summand in the case that it's not. Letting $\mu'$ denote $\mu/z_0$, we have
    \begin{align}E_*^{1, \mu} &= H_*^\mu(G, \partial^0)\\
    &\cong \left(H_*^{z_0}(\{x_0\}, \partial) \otimes H_*^{\mu'}(G', \partial)\right) \oplus \left(H_*^{1}(\{x_0\}, \partial) \otimes y_0 \otimes H_*^{\mu'/z_1}(G', \partial)\right) \label{eq: summands}\end{align}
    We refer to the summands of \eqref{eq: summands} as $A$ and $B$, respectively. By construction, $A$ and $B$ both have concentrated homology. Then if $A$ and $B$ are concentrated in the same rank (for example if one summand is trivial), then $E_*^{1, \mu}$ is concentrated, so $H_*^\mu$ is as well. 

    Now assume that $A$ and $B$ are concentrated in ranks $p+1$ and $q+1$, respectively, with $p \neq q$. The spectral sequence has only two pages, so $E_*^{2, \mu} = E_*^{\infty, \mu}$. The boundary map $d^1$ induced by $\partial^1$ for the second page is equivalent to the map $c_*$ on homology induced by the contraction $c: C_*^{\mu'}(G') \to C_*^{\mu'/z_1}(G')(-1)$ given by
    \begin{align*}
        c(x_1 \wedge v) &= v\\
        c(\hat x_1 \wedge v) &= 0.
    \end{align*}
    Here the $(-1)$ indicates twisting (reranking) by $-1$, since $c$ decreases rank. The only place where $c$ is not clearly a chain map is when applied to vectors of the form $x_1 \wedge \hat y_1 \wedge x_2 \wedge v$. In this case,
    \begin{align*}c\partial(x_1 \wedge \hat y_1 \wedge x_2 \wedge v) &= c(\hat x_1 \wedge y_1 \wedge \hat x_2 \wedge v + (-1)^r(x_1 \wedge \hat y_1 \wedge \partial(x_2 \wedge v))\\
    &= (-1)^r(\hat x_1 \wedge \hat y_1 \wedge \partial(x_2 \wedge v))\\
    &= (-1)^r \partial(\hat x_1 \wedge \hat y_1 \wedge x_2 \wedge v)\\
    &= (-1)^r\partial c(x_1 \wedge \hat y_1 \wedge x_2 \wedge v),\end{align*}
    where the $(-1)^r$ term accounts for a possible sign change coming from the boundary operator. This ``skew'' chain map still defines a map on homology groups.

    In general, $\mu_1 \in \{0, 1, 2, 3\}$, but if $\mu_1 = 0$ then $\mu'/z_1$ is not realizable on $G'$ (it is not even a monomial), and if $\mu_1 = 3$, then $\mu'$ is not realizable on $G'$. Then in this case, $\mu_1 \in \{1, 2\}$. We examine each separately:
    \begin{itemize}
        \item Say $\mu_1 = 1$. Then every tensor in $C_*^{\mu'/z_1}(G')$ is of the form $\hat x_1 \wedge \hat y_1 \wedge v$, so $c$ is surjective. The kernel of $c$ is the span of tensors of the form $\hat x_1 \wedge y_1 \wedge v$, which is equivalent to $y_1 \wedge C_*^{\mu'/z_1z_2}(G'') \cong C_*^{\mu'/z_1z_2}(G'')(-1)$. Then the short exact sequence
        \[0 \to C_*^{\mu'/z_1z_2}(G'')(-1) \to C_*^{\mu'}(G') \to C_*^{\mu'/z_1}(G')(-1) \to 0\]
        induces a long exact sequence on homology with support in at most 3 positions, by induction. Then the support of the exact sequence must be consecutive, so $p = q + 1$. Taking into account twisting and the fact that $\partial^1 = c_*$, the support of the long exact sequence must look like
        \begin{align*}
            0 &\to H_p^{\mu'}(G') \xrightarrow{d^1} H_{p-1}^{\mu'/z_1}(G') \to H_{p-2}^{\mu'/z_1z_2}(G'') \to 0
            \intertext{or}
            0 &\to H_{p-1}^{\mu'/z_1z_2}(G'') \to H_p^{\mu'}(G') \xrightarrow{d^1} H_{p-1}^{\mu'/z_1}(G')\to 0.
        \end{align*}
        Then $H_*^{\mu}(G) = E_*^{2, \mu}$ is concentrated either in rank $p+1$ (if $c_*$ is surjective) or rank $q+1$ (if $c_*$ is injective), and its support is isomorphic to the support of $H_*^{\mu'/z_1z_2}(G'')$.
        \item Now say $\mu_1 = 2$. This argument is more or less dual to the case $\mu_1 = 1$. Every tensor in $C_*^{\mu'}(G')$ is of the form $x_1 \wedge y_1 \wedge v$, so $c$ is injective. The cokernel of $c$ is isomorphic to  $C_*^{\mu'/z_1^2}(G'')(-1)$, so the corresponding short exact sequence of chain complexes is
        \[0 \to C_*^{\mu'}(G') \to C_*^{\mu'/z_1}(G')(-1) \to C_*^{\mu'/z_1^2}(G'')(-2)\to 0.\] As above, we must have $p = q + 1$. Then the homology long exact sequence has support that looks like
        \begin{align*}
            0 &\to H_p^{\mu'}(G') \xrightarrow{d^1} H_{p-1}^{\mu'/z_1}(G') \to H_{p-2}^{\mu'/z_1^2}(G'') \to 0 \intertext{or}
            0 &\to H_{p-1}^{\mu'/z_1^2}(G'') \to H_p^{\mu'}(G') \xrightarrow{d^1} H_{p-1}^{\mu'/z_1}(G') \to 0.
        \end{align*}
        Then $H_*^\mu(G)$ is concentrated either in rank $p+1$ (if $c_*$ is surjective) or rank $q+1$ (if $c_*$ is injective), with support isomorphic to the support of $H_*^{\mu'/z_1^2}(G'')$.
    \end{itemize}
    
\end{proof}

We are now ready to prove Theorem \ref{thm: concentrated homology}

\begin{proof}[Proof of Theorem \ref{thm: concentrated homology}]
    This is by induction. By Theorem \ref{lem: star concentration}, the star graph is granular. Then for any spider graph $G$ with leaf $x_0$ attached to a non-central vertex $x_1$, the graphs $G' = G \setminus x_0$ and $G'' = G' \setminus x_1$ are both granular by induction, so $G$ is granular by Lemma \ref{lem: concentrated induction}.
\end{proof}

\section{Path Graphs}\label{sec: Path}

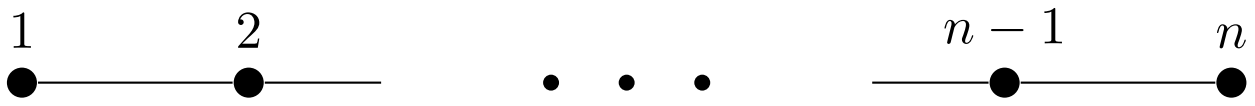
\begin{figure}[h]\centering
\begin{tikzpicture}[
  dot/.style={circle, fill, inner sep=2pt},
]

\node (c1) at (-1.5,0) {};
\node (c2) at (1.5,0) {};
\node[dot, label=above: $n-1$] (v3) at (2.5,0) {};
\node[dot, label=above: $n$] (v4) at (4,0) {};
\node[dot, label=above: $2$] (v2) at (-2.5,0) {};
\node[dot, label=above: $1$] (v1) at (-4,0) {};

\draw (v1) -- (v2);
\draw (v2) -- (c1);
\draw (c2) -- (v3);
\draw (v3) -- (v4);

\foreach \a in {-0.5, 0, 0.5}
  \fill (\a,0) circle (1.5pt);

\end{tikzpicture}  \caption{A path graph.}  
\end{figure}

In the case of $G = P_n$, a path graph with $n$ vertices, we have the following Lie algebra:
\[\mathcal{L}_G = \langle x_1,\dots, x_n \rangle \oplus \langle y_1,\dots, y_{n-1} \rangle,\]
where $x_i$ corresponds to the $i^{\text{th}}$ vertex and $y_i$ the edge joining vertices $i$ and $i+1$.

\begin{theorem}\label{thm: path case}
  When $G$ is a path graph of size $n$, \[ \dim(H_*(\mathcal{L}_{G})) = 2^{n-1}f_{n+1},\]
   where $f_n$ is the $n^{\text{th}}$ Fibonacci number given by $f_0=f_1=1$.
\end{theorem}

This is proven independently as \cite[Theorem 6.1]{aldi2026}.

\subsection{Euler Characteristic Formula}
We examine the Euler characteristic formula for the complex $C_*^{\mu}$.

For a basis element $v = x_{i_1}\wedge \cdots \wedge x_{i_r} \wedge y_{j_1} \wedge \cdots \wedge y_{j_s}$, let 
\[w(v) = z_{i_1}z_{i_2}\dots z_{i_r}(z_{j_1}z_{j_1+1})\cdots(z_{j_s}z_{j_s+1}),\]
where $z_1,\dots,z_n$ are commuting indeterminates. Denote the monomial $z_1^{\mu_1}\cdots z_n^{\mu_n}$ by $\mu$. Note that in the path case, for any $v$, we have $0\leq \mu_i \leq 3$ for all $i$. As we did with trees, one can define the subspace
\[C_r^{\mu} = \langle v\in C_r : w(v) = z_1^{\mu_1}\cdots z_n^{\mu_n} \rangle\]
and $H_*^{\mu}(\mathcal{L}_G) $ is homology of the subcomplex
\[\cdots \to C_{r+1}^{\mu} \to C_r^{\mu}\to C_{r-1}^{\mu}\to \cdots.\]

Finally, let $\chi_n(z_1,\dots,z_n)$ be the generating function for the Euler characteristic (with weight $w$):

\begin{align*}
    \chi_n(z_1,\dots, z_n) 
    &= \sum_\mu\sum_r (-1)^{r}\dim(C_r^{\mu}){\mu}\\
    &=\prod_{i=1}^n(1-z_i)\prod_{j=1}^{n-1}(1-z_jz_{j+1})\\
    &=\sum_\mu a_\mu \mu
\end{align*}

To compute the total dimension we use the following lemma, which we give a combinatorial proof later.

\begin{lemma}\label{lemma: Path characteristic}
    When $\chi_n(z_1,\dots, z_n)$ is expanded as
    \[\chi_n(z_1,\dots z_n) = \sum_\mu a_\mu {\mu},\]
    where the sum on $\mu$ is over monomials, we have $|a_\mu|= 1$. Furthermore, there are exactly $2^{n-1}f_{n+1}$ monomials $\mu$ with $a_\mu \neq 0$. 

\end{lemma}

\begin{example}
    Let $n=2$. The Euler characteristic formula is $\chi_2(z_1,z_2) = (1-z_1)(1-z_2)(1-z_1z_2) = 1-z_1 - z_2 + z_1^2z_2 + z_1z_2^2 - z_1^2z_2^2$. There are total of $6$ terms, each corresponding to $1, x_1,x_2, x_1\wedge y_1, x_2\wedge y_1, x_1\wedge x_2\wedge y_1$.
\end{example}

\begin{proof}[Proof of Theorem~\ref{thm: path case}]
Path graph is the special case of spider graph. Then by Theorem~\ref{thm: concentrated homology}, we know that $H_*^\mu(\mathcal{L}_G)$ is concentrated in some rank $d$, so we can write

\begin{align}
    \chi_n(z_1,\dots, z_n)&= \sum_\mu\sum_r (-1)^{r}\dim(H_r^{\mu}(\mathcal{L}_G)){\mu}\\
    &=\sum_\mu (-1)^{d}\dim(H_{d}^\mu(\mathcal{L}_G)){\mu} 
\end{align}

By Lemma~\ref{lemma: Path characteristic} the coefficients $a_\mu \neq 0$ are equivalent to $(-1)^{d}\dim(H^\mu_{d}(\mathcal{L}_G))$. This shows that the dimension of nontrivial homology $H_{*}^{\mu}(\mathcal{L}_G)$ is $1$.

Finally, to obtain the total homology, by Lemma~\ref{lemma: Path characteristic}, we have \[\dim(H_*(\mathcal{L}_G) )= \sum_{\mu} \dim(H_*^\mu (\mathcal{L}_G)) = \sum_\mu |a_\mu| = 2^{n-1}f_{n+1}.\]
\end{proof}


\subsection{Combinatorial Proof of Lemma~\ref{lemma: Path characteristic}}


Let $\mathcal{Z}_n$ be the set of all monomials with nonzero coefficients that appear in $\chi_n(z_1,\dots,z_n)$. Denote each monomial $\mu=z_1^{\mu_1}\cdots z_n^{\mu_n}$ by their exponents $\mu_1\cdots \mu_n$. We have the following monomials for $n=1,2$ and $3$. 

\begin{align*}
    \mathcal{Z}_1 &= \{0,1\}\\
    \mathcal{Z}_2 &= \{00,01,10,21,12,22\}\\
    \mathcal{Z}_3  &= \left\{\begin{array}{ccccc}
        000 & 100 & 010& 001 & 101\\
        012 & 112& 022& 021 & 111\\
        232 & 132 & 222 & 231 & 131\\
        220 & 120 & 210 & 211 & 121
    \end{array}\right\}
\end{align*}
\newcommand{\Pone}{P_{00/01}}
\newcommand{\Ptwo}{P_{00/01}}
\newcommand{\Ponehat}{\hat{P}_{00/01}}\newcommand{\Ptwohat}{\hat{P}_{00/01}}

The idea is to classify the monomials in $\mathcal{Z}_n$ into $2^{n-1}$ disjoint sets $P^n_i$ of size $f_{n+1}$. For $n=3$,
partition the monomials of $\mathcal{Z}_3$ into four parts, $P_1^3,P_2^3,P_3^3$ and $P_4^3$ by row, resulting $2^2$ parts of size $f_4=5$.

 To build $\mathcal{Z}_{n+1}$ from $\mathcal{Z}_n$, we give an algorithm where each part $P_i^n$ of size $f_{n+1}$ produces two distinct parts $P^{n+1}_{i_1},P^{n+1}_{i_2}$ of size $f_{n+2}$. To each part $P^n_i$ we apply the following two operations $\phi_n,\psi_n:\mathcal{Z}_n \to \mathcal{Z}_{n+1}$ to obtain monomials $\mu'\in\mathcal{Z}_{n+1}$. Each operation contains two parts where each part produces $f_{n+1}$ and $f_n$ many monomials.

\begin{enumerate}
    \item $00/01$-operation ($\phi_n$):
\begin{enumerate}
    \item[(i)] For all $\mu \in P_i^n$, $\phi_{n}(\mu) = \mu'$, where $\mu'_i = \mu_i$ for $i\in 1,\dots, n$ and $\mu'_{n+1} = 0$.
    \item[(ii)] For $\mu$ such that $\mu_1\cdots \mu_{n-1}(\mu_n-1) \notin P^n_i$, $\phi^*_n(\mu) = \mu'$, where $\mu'_i = \mu_i$ for $i\in 1,\dots, n$ and $\mu'_{n+1} = 1$
\end{enumerate}

\item $11/12$-operation ($\psi_n$):
\begin{enumerate}
      \item[(i)] For all $\mu\in P^n_i$, $\psi_{n}(\mu) = \mu'$, where $\mu'_i  = \mu_i$ for $i \in 1,\dots, n-1$, $\mu'_{n} = (\mu_n+1)$ and $\mu'_{n+1} =2$.
    \item[(ii)] For $\mu$ such that $\mu_1\cdots \mu_{n-1}(\mu_n+1) \notin P^n_i$, $\psi^*_{n}(\mu) = \mu'$, where $\mu_i' = \mu_i$ for $i\in 1,\dots, n-1$, $\mu'_n = \mu_n + 1$ and $\mu'_{n+1} = 1$.
\end{enumerate}
\end{enumerate}

\begin{example}
    We apply the two operations to $P^3_1$ to obtain monomials of $\mathcal{Z}_4$. From $00/01$-operation via $\phi_{3}$ we obtain $\{0000,1000,0100,0010,1010\}$ and via $\phi^*_{3}$ we obtain $\{0001,1001,0101\}$. We cannot apply $\phi^*_{3}$ to monomials $001$ and $101$ because $000$ and $100$ are both in $P^3_1$. From $11/12$-operation via $\psi_{3}$ we obtain $\{0012,1012,0112,0022,1022\}$ and via $\psi_{3}^*$ we obtain $\{0111,0021,1021\}$. We cannot apply $\psi_{3}^*$ to monomials $000$ and $100$ because $001$ and $101$ are both in $P^3_1$.
\end{example}



\begin{prop}
    For each operation on $\mathcal{Z}_n$, (i) gives $f_{n+1}$ many monomials and (ii) gives $f_{n}$ many monomials. The combined image of each part then results total of $f_{n+2}$ many monomials for each part.
\end{prop}

\begin{proof}
    Clearly each operation is injective. Also, $\mu'\in \mathcal{Z}_{n+1}$ obtained from $\phi_{n}$ and $\phi_{n}^{*}$ are distinct from each other and similar argument for $\psi_n$ and $\psi_n^*$.  It is sufficient to show that for $\phi_{n}^{*}$ and $\psi_n^*$, there are $f_{n}$ many $\mu$ that satisfy the condition for (ii). 

    We first show this for 00/01-operation. We prove this by induction with base case $n=3$, shown in the example above. For inductive step we assume the statement up until $n-1$. Each part $P^{n}_i \subset \mathcal{Z}_n$ is obtained from either $00/01$-operation or $11/12$-operation on $\mathcal{Z}_{n-1}$. 

    Suppose $P^n_i$ is obtained from 00/01-operation. By the inductive hypothesis $|P^{n}_i| = f_{n+1}$ where $f_{n}$ many monomials are obtained from $\phi_{n-1}$ and $f_{n-1}$ many are from $\phi_{n-1}^*$. Suppose $\mu\in P^n_i$ is obtained from $(ii)$, in particular, $\phi^*_{n-1}(\mu'') = \mu$ for some $\mu''\in \mathcal{Z}_{n-1}$. Then $\mu_n=1$ and $\mu =\mu''_1\dots\mu''_{n-1}(\mu_n-1) = \mu''_1\dots\mu''_{n-1}0 = \phi_{n-1}(\mu'') \in P_i^n$. Then such $\mu$ is not eligible for $\phi^{*}_{n}$. If $\mu$ is obtained from $\phi_{n-1}$, $\mu_n = 0$ and $\mu =\mu''_1\dots \mu''_{n-1}(-1)\not\in P_i^n$. So there are exactly $f_n$ many monomials in $P_i^n$ that satisfy the condition of (ii).

    Suppose now $P^n_i$ is obtained from 11/12-operation. Suppose $\mu\in P_i^n$ and $\mu =\psi_{n-1}(\mu'')$, in particular $\mu_{n-1} = \mu''_{n-1}+1$ and $\mu_n = 2$. Then if $\mu''$ satisfy the condition for $\psi_{n-1}^*$, we have $\nu =\mu_1\cdots\mu_{n-1}(\mu_n-1) = \mu_1''\cdots(\mu''_{n-1}+1)1 =\psi^*_{n-1}(\mu'')\in P_n^i$. If not, then $\nu\not\in P_n^i$. By induction hypothesis, there are $f_{n-1}$ monomials that satisfied such condition. So we have $f_n -f_{n-1} =f_{n-2}$ many monomials that satisfy the condition when $\mu$ is from $\psi_{n-1}$. Suppose $\mu = \psi_{n-1}^*(\mu'')$. Then $\mu=\mu''_1\cdots (\mu''_{n-1}+1)2$ and $\mu_1\cdots (\mu_n+1) = \mu_1\cdots \mu_{n-1}2\not\in P_i^n$. There are $f_{n-1}$ many of these. Then in total there are $f_{n-2}+ f_{n-1} = f_n$ many monomials that satisfy the condition, concluding that 00/01-operation on $P^n_i$ produces total of $f_{n+1}+f_n = f_{n+2}$ monomials in $\mathcal{Z}_{n+1}$.

    We have similar argument for 11/12-operation, dividing it into two cases, when $P^n_i$ is obtained from either $\phi_{n-1},\phi^*_{n-1}$ or $\psi_{n-1},\psi^*_{n-1}$.
\end{proof}

\begin{prop}
    The new sets $P_i^{n+1}$ obtained from applying the two operations on $\mathcal{Z}_n$ are disjoint.
\end{prop}

\begin{proof}
   We first show that the new sets $P_i^{n+1}$ are pairwise disjoint by induction starting with the base case of $n=2$ showing that the two operations give the complete list of monomials of $\mathcal{Z}_3$. The two parts of size $f_3=3$ are $\{00,01,10\}$ and $\{21,12,22\}$ and applying two operations to each part gives the complete list of $\mathcal{Z}_3$.

   For the induction step, we assume the statement up until $n-1$ and show that $\phi_n$'s and $\psi_n$'s produces $2^n$ many distinct set $P_i^{n+1}$. Suppose not, then we only need to consider the case where there exist $\nu,\mu\in \mathcal{Z}_n$ such that $\nu\neq \mu$ and $\phi^*_{n}(\mu) = \psi^*_{n}(\nu)$. Then $\phi^*_{n}(\mu) = \mu_1\cdots \mu_n1 = \psi^*_n(\nu) = \nu_1\cdots (\nu_n +1)1$, so $\mu_i = \nu_i$ for $i=1,\dots, n-1$ and $\mu_n = \nu_n +1$. This also shows that $\mu$ and $\nu$ cannot be in the same part $P^n_k$ because $\nu$ satisfy the condition for $\psi^*_n$, which means $\nu_1\cdots (\nu_n+1) = \mu \notin P^n_j$. So let $\mu\in P^n_j$ and $\nu\in P^n_k$. For any monomial $\mu\in \mathcal{Z}_n$, $\mu_n = \{0,1,2\}$, so the possible $(\mu_n,\nu_n)$ are $(1,0)$ and $(2,1)$. Let $\mu'',\nu''\in \mathcal{Z}_{n-1}$ be the pre-image of $\mu$ and $\nu$ respectively. There are two cases: $\mu''$ and $\nu''$ are contained in the same part $P^{n-1}_k$ and $\mu''$ and $\nu''$ are in two distinct parts $P^{n-1}_k$ and $P^{n-1}_\ell$.

   Suppose $\mu''$ and $\nu''$ are contained in the same part. If $(\mu_n,\nu_n) = (2,1)$, then that implies $\mu = \psi_{n-1}(\mu'')$ and $\mu'' = \mu_1\cdots (\mu_{n-1}-1)$. We can't have $\nu = \psi^*_{n-1}(\nu)$ because that would mean $\mu$ and $\nu$ are in the same part. If $\nu = \phi^*_{n-1}(\nu'')$ then by the condition of $\phi^*$ on $\nu'' = \nu_1\cdots \nu_{n-1}$, we have $\nu_1\cdots (\nu_{n-1}-1) = \mu_1\cdots(\mu_{n-1}-1) = \mu''\not\in P^{n-1}_k$, which is a contradiction. Similarly if $(\mu_n,\nu_n) = (1,0)$, that implies $\nu = \phi_{n-1}(\nu'')$ and $\nu'' = \nu_1\cdots \nu_{n-1}$. We then have $\mu = \psi^*_{n-1}(\mu'')$ and by the condition of $\psi^*$ on $\mu'' = \mu_1\cdots (\mu_{n-1}-1)$, $\mu_1\dots\mu_{n-1} =\nu_1\cdots \nu_{n-1} = \nu'' \not\in P^{n-1}_k$, which is a contradiction.

   Now suppose $\mu''\in P^{n-1}_k$ and $\nu''\in P^{n-1}_\ell$. If $(\mu_n,\nu_n)=(2,1)$, then that implies $\mu = \psi_{n-1}(\mu'')$ where $\mu'' = \mu_1\cdots (\mu_{n-1}-1)$. If $\nu = \psi^*_{n-1}(\nu'')$, then $\nu'' = \nu_1\cdots (\nu_{n-1}-1)= \mu_1\cdots (\mu_{n-1}-1) = \mu''$ but by inductive hypothesis, if $\mu''$ and $\nu''$ are in different parts, so $\mu'' \neq \nu''$. If $\nu = \phi^*_{n-1}(\nu'')$ then $\nu'' = \nu_1\cdots \nu_{n-1} = \mu_1\cdots \mu_{n-1}$. Then $\mu''$ is eligible for $\psi^*_{n-1}$ because $\mu_1''\cdots (\mu_{n-1}''+1 )= \mu_1\cdots \mu_{n-1}=\nu_1\cdots \nu_{n-1}= \nu'' \in P^{n-1}_{\ell}$ so by inductive hypothesis, $\mu''_1\cdots(\mu_{n-1}''+1) \not\in P^{n-1}_{\ell} $. But $\psi_{n-1}^*(\mu'') = \mu_1''\cdots (\mu''_{n-1}+1)1 = \mu_1\cdots \mu_{n-1}1 = \nu$, which contradicts the inductive hypothesis.

    Similarly if $(\mu_n,\nu_n) = (1,0)$, that implies $\nu = \phi_{n-1}(\nu'')$ where $\nu'' = \nu_1\cdots\nu_{n-1}$. If $\mu = \phi^*_{n-1}(\mu'')$, then $\mu'' = \mu_1\cdots \mu_{n-1} = \nu''$, which is a contradiction. If $\mu = \psi^*_{n-1}(\mu'')$ then $\mu'' = \mu_1\cdots (\mu_{n-1}-1) = \nu_1\cdots (\nu_{n-1}-1)\in P^{n-1}_k$. Then $\nu''$ is eligible for $\phi^*_{n-1}$ because $\nu_1''\cdots (\nu''_{n-1}-1)$ cannot be in both $P^{n-1}_k$ and $P^{n-1}_\ell$, but $\phi^*_{n-1}(\nu'') = \nu_1\cdots \nu_{n-1}1 = \mu_1\cdots \mu_{n-1}1= \mu$, which is again a contradiction. This shows that the sets $P_i^{n+1}$ are pairwise distinct and every monomial created from the operations is unique.\end{proof}

    \begin{prop}
         All monomials in $\mathcal{Z}_{n+1}$ are obtained from the two operations, i.e. $\mathcal{Z}_{n+1} = \bigcup_{i=1}^{2^n}P_i^{n+1}$.
    \end{prop}\begin{proof}
    To show that the union of all $P_i^{n+1}$ is equal to $\mathcal{Z}_{n+1}$, consider the Euler characteristic $$\chi_{n+1}(z_1,\dots,z_{n+1}) = \chi_n(z_1,\dots,z_n)\cdot (1-z_{n+1})\cdot (1-z_{n}z_{n+1}) = \chi_n(z_1,\dots,z_n) \cdot (1 - z_{n+1} - z_{n}z_{n+1} + z_{n}z_{n+1}^2).$$
    Each monomial in the new factor is equivalent to the $00/01$- and $11/12$-operation. Note that the monomials from $\chi_n$ multiplied to $1$ do not contain $z_{n+1}$ and therefore are all distinct from the rest of the monomials in $\chi_{n+1}$. Similarly the monomials from $\chi_n$ multiplied to $z_{n}z_{n+1}^2$ are also distinct because no other monomials in $\chi_{n+1}$ contains $z_{n+1}^2$. These corresponds to the (i) part of the two operations. 
    
    We now consider the monomials of $\chi_{n+1}$ that are obtained from multiplying $z_{n+1}$ and $z_nz_{n+1}$. We first show that if $\mu,\nu\in \mathcal{Z}_n$ such that $\mu\cdot z_{n+1} = \nu\cdot z_nz_{n+1}$, then $\mu$ and $\nu$ are of opposite sign and does not appear as a monomial in $\mathcal{Z}_{n+1}$ by induction.

    For the base case $n=2$, such $(\mu,\nu)$ are $(z_2,1)$ and $(z_1^2z_2^2,z_1^2z_2)$ and both pairs have opposite signs for $\mu$ and $\nu$. For the inductive step, suppose the statement is true up until $n-1$ and consider the case of $n$ and let $\mu,\nu\in \mathcal{Z}_n$ such that $\mu_i = \nu_i$ for $i=1,\dots, n-1$ and $\mu_n = \nu_n+1$. Denote $\mathrm{sgn}(\mu)$ the sign of $\mu$. The possible $(\mu_n,\nu_n)$ are $(1,0)$ and $(2,1)$.

    If $(\mu_n,\nu_n) = (1,0)$, then that implies that $\nu = \nu''\cdot 1$ for $\nu'' \in \mathcal{Z}_{n-1}$ such that $\nu'' = \nu_1\cdots\nu_{n-1}$ and $\mathrm{sgn}(\nu) = \mathrm{sgn}(\nu'')$. If $\mu = \mu''\cdot (z_{n-1}z_n)$ for some $\mu'' \in \mathcal{Z}_{n-1}$, then $\mu'' = \mu_1\cdots(\mu_{n-1}-1) = \nu_1\cdots(\nu_{n-1}-1)$, which means $\mu =\mu''\cdot z_{n-1}z_n = \nu''\cdot z_n$. Then by the induction hypothesis, such $\mu$ would not appear as a monomial in $\mathcal{Z}_n$. So the only possibility is $\mu = \mu''\cdot z_n$, where $\mu'' = \mu_1\cdots \mu_{n-1} = \nu''$. Then $\mathrm{sgn}(\mu)\neq \mathrm{sgn}(\mu'') = \mathrm{sgn}(\nu'') = \mathrm{sgn}(\nu)$, so the statement still holds. 

    If $(\mu_n,\nu_n) = (2,1)$, then this implies $\mu = \mu''\cdot z_{n-1}z_{n}^2$, where $\mu'' = \mu_1\cdots(\mu_{n-1}-1)$. If $\nu = \nu''\cdot z_n$, then by the similar argument, $\nu = \nu''\cdot z_n = \mu''\cdot z_{n-1}z_n$ so such $\nu$ cannot exist in $\mathcal{Z}_n$. If $\nu = \nu''\cdot z_{n-1}z_n$, then $\nu'' = \mu''$ and $\mathrm{sgn}(\mu) = \mathrm{sgn}(\mu'') \neq \mathrm{sgn}(\nu)$.

    Finally we show that such monomials $\mu$ and $\nu$ are equivalent to the monomials not eligible for $\phi_n^*$ and $\psi_n^*$. From the argument above, we know that the two possible cases are when $(\mu_n,\nu_n) = (1,0)$ and $(\mu_n,\nu_n) = (2,1)$. For the case $(\mu_n,\nu_n) = (1,0)$, we know that $\nu = \nu''\cdot 1$ and $\mu = \mu''\cdot z_n$, where $\nu'' = \mu''$. This is equivalent to $\phi_{n-1}$ and $\phi_{n-1}^*$ operation on $\mu''$, which implies that $\mu$ and $\nu$ are in the same part $P_k^n$ and neither $\mu$ nor $\nu$ are eligible for $\phi_n^*$ and $\psi_n^*$.

    For the case $(\mu_n,\nu_n) = (2,1)$, we know that $\mu = \mu''\cdot z_{n-1}z_n^2$ and $\nu = \nu''\cdot z_{n-1}z_n$ for $\mu'' = \nu''$. Similarly, this implies that $\mu$ and $\nu$ were obtained from applying $\psi_{n-1}$ and $\psi_{n-1}^*$ to $\mu''$, which implies that $\mu$ and $\nu$ are in the same part $P_\ell^n$ and they are not eligible for $\phi_n^*$ and $\psi_n^*$.
    
    


\end{proof}

\section{$\ssym_{n-1}$ actions on $H_*(\mathcal{L}_G)$ for the case of Star graphs}\label{sec: star rep}
 $\mathcal{L}$ has a natural $\ssym_{n-1}$ action induced by permuting the leaves of $G$, for which the (co)boundary operator is equivariant. Denote by $S^\lambda$ the irreducible representation (Specht module) of $\ssym_{n-1}$ corresponding to the partition $\lambda$ of $n-1$.

When $G$ is a star graph, the Lie algebra homology $H_*(\mathcal{L}_G)$ has complex $C_r = \wedge^r \mathcal{L}_G$ with boundary $\partial_r: C_r \to C_{r-1}$ defined by:
\begin{equation*}
    \partial_r(x_n \wedge x_{i_1}\wedge \cdots\wedge x_{i_s}\wedge y_{j_1}\wedge \cdots \wedge y_{j_t}) = \sum_{u=1}^s(-1)^{u-1+s-1} y_{i_u}\wedge x_{i_1}\wedge \cdots \wedge \hat{x}_u \wedge \cdots \wedge x_{i_s} \wedge y_{j_1}\wedge \cdots \wedge y_{j_t}
\end{equation*}
for basis elements that contain $x_n$. For basis elements $v$ that do not contain $x_n$, $\partial(v) = 0$.

The coboundary $\delta = \partial^*$ induced by dualizing with respect to $x_i$ and $y_i$ is given by:

\begin{equation}\label{thm: unify V and W}
    \delta(x_{i_1}\wedge \cdots \wedge x_{i_s} \wedge y_{j_1} \wedge \cdots \wedge y_{j_t}) = \sum_{v=1}^t(-1)^{s+v-1}(x_{i_1} \wedge \cdots \wedge x_{i_s} \wedge y_{j_1}\wedge \cdots \wedge \hat{y}_{j_v} \wedge (x_{j_v}\wedge x_n)\wedge \cdots y_{j_t}).
\end{equation}

Note that every term of $\delta(v)$ contains an $x_n$ so $\delta(v) = 0$ if $v$ contains $x_n$. Now we describe the Laplacian $\Lambda = \partial\delta + \delta\partial$ and its eigenvalues (recall that the kernel of $\Lambda$ is isomorphic to $H_*$).

Let $P = \{p_1,\dots, p_m\}$ be a subset of $[n-1]$. Denote $x_P:= x_{p_1}\wedge \cdots \wedge x_{p_m}$ and $y_P:= y_{p_1}\wedge \cdots \wedge y_{p_m}$. It is helpful to write a basis element $v$ as following:

\[v = \begin{cases}
    x_A \wedge y_B \wedge x_U \wedge y_U &\text{or}\\
    x_n \wedge x_A \wedge y_B \wedge x_U \wedge y_U,
\end{cases}\]

where $(A,B,U,V)$ is an ordered set partition of $[n-1]$, where $A$ is the set of indices in $v$ that only appear as indices of $x_i$, $B$ is the set of indices in $v$ that only appear as indices of $y_j$, $U$ is the set of indices that appears as indices of both $x_i$ and $y_j$, and finally $V$ is the set of indices that do not appear in both $x_i$ and $y_j$. 

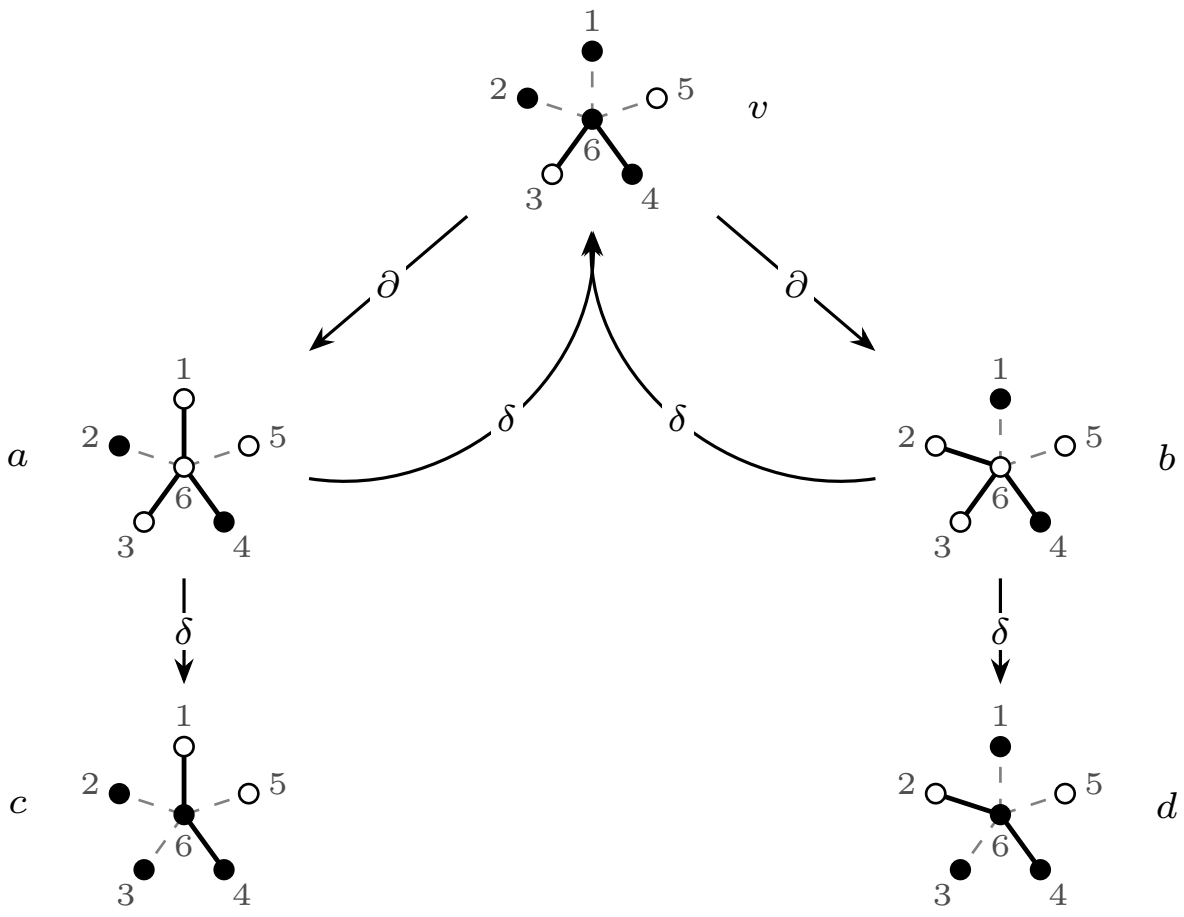
\begin{figure}
    \centering
      \begin{tikzpicture}[
      ar/.style={-{Stealth[length=1.7mm]},semithick},
      op/.style={font=\scriptsize,midway,fill=white,inner sep=1pt},
      nm/.style={font=\scriptsize}]

    \node (v) at (0,2.3)     {\gV};
    \node (a) at (-2.7,0)    {\gA};
    \node (b) at (2.7,0)     {\gB};
    \node (c) at (-2.7,-2.3) {\gC};
    \node (d) at (2.7,-2.3)  {\gD};

    \node[nm] at ([shift={(1.1,0)}]v.center)  {$v$};
    \node[nm] at ([shift={(-1.1,0)}]a.center) {$a$};
    \node[nm] at ([shift={(1.1,0)}]b.center)  {$b$};
    \node[nm] at ([shift={(-1.1,0)}]c.center) {$c$};
    \node[nm] at ([shift={(1.1,0)}]d.center)  {$d$};

    \draw[ar] (v) -- (a) node[op]{$\partial$};
    \draw[ar] (v) -- (b) node[op]{$\partial$};
    \draw[ar] (a) -- (c) node[op]{$\delta$};
    \draw[ar] (b) -- (d) node[op]{$\delta$};
    \draw[ar] (a) to[bend right=50] node[op]{$\delta$} (v);
    \draw[ar] (b) to[bend left=50]  node[op]{$\delta$} (v);
  \end{tikzpicture}\caption{An example of the action of the Laplacian on the simple tensor $v = x_6 \wedge x_1 \wedge x_2 \wedge x_4 \wedge y_3 \wedge y_4$. Bullets and solid lines indicate inclusion in the tensor, while circles and dashed lines indicate exclusion.}
    \label{fig:placeholder}
\end{figure}

\begin{lemma}\label{lem: laplacian on alpha}
    With notation as above we have:
    \begin{equation}\label{eq: Lap with xn}
        \Lambda(x_n \wedge x_A \wedge y_B \wedge x_U \wedge y_U) = \left(|A| - \sum_{\substack{a\in A \\ b\in B}} (a,b) \right) \cdot v
    \end{equation}
    and
    \begin{equation}\label{eq: Lap without xn}
        \Lambda(x_A \wedge y_B \wedge x_U \wedge y_U) = \left(|B| - \sum_{\substack{a\in A \\ b\in B}} (a,b) \right) \cdot v,
    \end{equation}
where $(a,b)$ is the transposition in $\ssym_{n-1}$.
\end{lemma}

\begin{proof}
Note that $\delta\partial(x_A\wedge y_B)$ and $\partial\delta(x_n\wedge x_A \wedge y_B)$ disappear, and $\Lambda$ acts trivially on $x_U\wedge y_U$. It is sufficient to consider the case of 
       \begin{equation*}
        \partial\delta(x_A \wedge y_B) \quad \text{ and} \quad \delta\partial(x_n\wedge x_A \wedge y_B)
    \end{equation*}

In the first case, we have
    \begin{align*}
        \partial\delta & (x_{a_1} \wedge \cdots \wedge x_{a_s} \wedge y_{b_1}\wedge \cdots \wedge y_{b_t}) \\
        &=\partial\left( \sum_{j=1}^t (-1)^{s+j-1} x_A \wedge y_{b_1}\wedge \cdots \wedge \hat{y}_{b_j}\wedge (x_{b_j} \wedge x_n) \wedge y_{b_t}\right)\\
        &=\left( \sum_{j=1}^t (-1)^{s+j-1} [x_{b_j}, x_n]\wedge x_A \wedge y_{b_1}\wedge \cdots \wedge \hat{y}_{b_j}\wedge \cdots \wedge y_{b_t}\right) \\
        &+ 
        \left( \sum_{i=1}^s \sum_{j=1}^t (-1)^{s+j-1 +(i-1) + (j+s-1)} [x_{a_i}, x_n] \wedge x_{a_1}\wedge \cdots \wedge \hat{x}_{a_i}\wedge \cdots \wedge x_{a_s}\wedge y_{b_1} \wedge \cdots \wedge \hat{y}_{b_j}\wedge x_{b_j} \wedge  \cdots \wedge y_{b_t} \right).
    \end{align*}

    In the last expression denote the first sum $|B|\cdot(x_A \wedge y_B)$. The term $(-1)^{s+j-1}$ is canceled by moving $y_{b_j}$ from the front back to its proper position. In the second sum, the sign $(-1)^{i-1}$ accounts for moving $x_{a_i}$ to the front of the wedge product whereas the sign $(-1)^{j+s-1}$ accounts for moving $x_n$ to the second wedge position. Then we have:
    \begin{align*}
        \partial\delta(x_A \wedge y_B) &= |B|\cdot(x_A\wedge y_B) + \sum_{i=1}^s \sum_{j=1}^t(-1)^{i-1} y_{a_i} \wedge x_A \wedge \hat{x}_{a_i} \wedge y_{b_1} \wedge \cdots \wedge \hat{y}_{b_j}\wedge x_{b_j}\wedge y_{b_t}\\
        &= |B|\cdot(x_A \wedge y_B) + \sum_{i=1}^s\sum_{j=1}^t x_{a_1} \wedge \cdots \wedge y_{a_i}\wedge\cdots \wedge x_{a_s} \wedge y_{b_1}\wedge \cdots \wedge x_{b_j} \wedge \cdots \wedge y_{b_t}\\
        &= |B|\cdot(x_A \wedge y_B) - \sum_{i=1}^s\sum_{j=1}^t x_{a_1}\wedge \cdots \wedge x_{b_j}\wedge \cdots \wedge x_{a_s}\wedge y_{b_1}\wedge \cdots \wedge y_{a_i} \wedge \cdots \wedge y_{b_t}\\
        &= |B|\cdot(x_A \wedge y_B) - \left(\sum_{i=1}^s\sum_{j=1}^t
(a_i,b_j)\right) (x_A \wedge y_B)\\
&= \left(|B| - \sum_{\substack{a\in A \\ b\in B}}(a,b)\right)(x_A\wedge y_B).
\end{align*}

The minus sign arises because both $y_{a_i}$ and $x_{b_j}$ must move past $x_{a_i+1},\dots, x_{a_s},y_{b_1},\dots , y_{b_{j-1}}$ and they must move past each other.

Next we compute $\delta\partial (x_n\wedge x_A \wedge y_B).$


\begin{align*}
    \partial(x_n\wedge x_A \wedge y_B) &=\sum_{i=1}^s(-1)^i[x_{a_i},x_n]\wedge x_{a_1}\wedge \cdots \wedge \hat{x}_{a_i}\wedge \cdots \wedge x_{a_s}\wedge y_B\\
    &= \sum_{i=1}^s (-1)^iy_{a_i}\wedge x_{a_1}\wedge \cdots \wedge \hat{x}_{a_i}\wedge \cdots \wedge x_{a_s}\wedge y_B
\end{align*}

Applying $\delta$ to both sides gives:

\begin{align*}
    \delta\partial(x_n\wedge x_A \wedge y_B) &= \sum_{i=1}^s(-1)^i (x_{a_i}\wedge x_n)\wedge x_{a_1}\wedge \cdots \wedge \hat{x}_{a_i}\wedge \cdots \wedge x_{a_s}\wedge y_B \\
    &\quad + \sum_{i=1}^s\sum_{j=1}^t(-1)^{i+(s+j-1)}y_{a_i}\wedge x_{a_i}\wedge \cdots \wedge \hat{x}_{a_i} \wedge \cdots \wedge x_{a_s}\wedge y_{b_1}\wedge \cdots \wedge \hat{y}_{b_j} \wedge (x_{b_j} \wedge x_n) \wedge y_{b_t} \\
    & = s\cdot(x_n\wedge x_A \wedge y_B) \\
    & \quad + \sum_{i=1}^s\sum_{j=1}^t(-1)^{i + (s+j-1) + (i-1)+(s+j)}x_n\wedge x_{a_1}\wedge \cdots \wedge y_{a_i}\wedge \cdots \wedge x_{a_s} \wedge y_{b_1}\wedge \cdots \wedge x_{b_j}\wedge \cdots \wedge y_{b_t}\\
    &= s(x_n\wedge x_A \wedge y_B) - \sum_{i=1}^s\sum_{j=1}^t (a_i,b_j) \cdot(x_n\wedge x_A \wedge y_B)
\end{align*}
\end{proof}

For each $s,t$, let $V[s,t]$ be the span of all $x_A \wedge y_B$ where $|A| = s$, $|B| = t$, and $A \sqcup B = [n-1]$ (so $t + s = n-1)$. We see that
\begin{equation*}
    V[s,t] \cong (1^s \otimes 1^t)_{\ssym_s \times \ssym_t}^{\ssym_{s+t}}.
\end{equation*}

By the Littlewood--Richardson rule (see \cite[Section 1.9]{Macdonald}), 
\begin{equation*}
    V[s,t] \cong \bigoplus_{i=0}^{\min(t, s)} S^{2^i,1^{t + s-2i}}.
\end{equation*}

By Lemma~\ref{lem: laplacian on alpha}, we have shown that $\Lambda V[s,t] \subseteq V[s,t]$. For a partition $\lambda$ thought of as a Young diagram, denote $c_{\lambda} = \sum_{(u, v) \in \lambda} (v - u)$. We now compute the eigenvalues of $\Lambda$ acting on $V[s,t]$. 

\begin{theorem}\label{thm: lap-eigen}

The Laplacian acts as the scalar

\begin{equation}\label{eq: mui}
    \mu_i = t-\binom{s}{2} - \binom{t}{2} - C_{2^i,1^{t + s-2i}}
\end{equation}

on the irreducible $S^{2^i,1^{t + s-2i}}$ contained in $V[s,t]$. Furthermore, 
\begin{enumerate}
    \item if $t \leq s$, then $\mu_t = 0$,
    \item if $t > s$, then $\mu_s = t - s$, and
    \item $\mu_i > \mu_{i+1}$ for all $i <\min(t, s)$.
\end{enumerate}
\end{theorem}

\begin{proof}
Note that $(i,j)\cdot x_A\wedge y_B = -x_A \wedge y_B$ if $i$ and $j$ are both in $A$ or are both in $B$. Then we can rewrite \eqref{eq: Lap without xn} as 

        \begin{align*}
    \Lambda(x_A \wedge y_B) &= \left(t - \sum_{\substack{a\in A\\b\in B}} (a,b) - \left(\binom{s}{2} + \sum_{\substack{i,j \in A \\ i<j}} (i,j)\right)  - \left(\binom{t}{2} + \sum_{\substack{i,j\in B\\ i<j}} (i,j)\right)\right) \cdot (x_A \wedge y_B)\\
    & = \left( t - \binom{s}{2} - \binom{t}{2} - \sum_{\substack{i,j\in A\cup B\\ i<j}} (i,j)\right) \cdot (x_A \wedge y_B).
\end{align*}

It is well-known (see \cite[Lemma 5.1 (i)]{Srinivasan} or \cite[Exercise 5.16.2]{EGHLSVY}) that the operator \[\sum_{\substack{ i,j \in A\cup B \\ i<j}}(i,j)\] acts as the scalar $c_{\lambda} = \sum_{(u,v)\in \lambda} (v-u)$ when it acts on a copy of the irreducible $S^\lambda$ of $\ssym_{t + s}$ in $V[s,t]$, which yields \eqref{eq: mui}.

The rest of the lemma will follow from the fact that
\begin{equation}\label{eq: content}
    C_{2^i,1^{t + s-2i}} = -\binom{t + s-i}{2} - \binom{i-1}{2} +1,
\end{equation}
taking the sum of the contents by column. 

For (1), we have
\begin{align*}
\mu_t &= t-\binom{s}{2} - \binom{t}{2} + \binom{t + s-t}{2} + \binom{t-1}{2} - 1\\
&= t-\binom{t}{2} + \binom{t-1}{2} -1\\
&= 0.
\end{align*}

For (2),
\begin{align*}
    \mu_s &= t - \binom{s}{2} - \binom{t}{2} + \binom{t + s - s}{2} + \binom{s - 1}{2} - 1\\
    &= t - \binom{s}{2} + \binom{s-1}{2} - 1\\
    &= t - s.
\end{align*}

Finally, for (3),

\begin{align*}
    \mu_i - \mu_{i-1} &= C_{2^{i-1},1^{t + s-2i+2}}-C_{2^i1^{t + s-2i}} \\
    &= (i-2) - (t + s-i)\\
    &= 2i-t - s -2
\end{align*}

Because $i\leq \min(t, s)$, we have $i \leq  \frac{t + s}{2}$, so $\mu_i - \mu_{i-1} < 0$. Then we deduce that $\mu_i > \cdots > \mu_{\min(t, s)} \geq 0$ for all $i < \min(t, s)$.

\end{proof}
This gives the following:

\begin{prop}\label{prop: kernel for V}
    For each $s,t$, the kernel of the Laplacian on the space $V[s,t]$ is the irreducible indexed by $2^{t}1^{s-t}$ if $t\le s$ and $0$ otherwise.
\end{prop}

\begin{proof}
    The eigenspaces for $\Lambda$ are the irreducible $\ssym_{s+t}$ representations inside $V[s, t]$. The corresponding eigenvalues are computed in Theorem \ref{thm: lap-eigen}. Since $\mu_i > \mu_{i+1}$ for all $i$, we have $\mu_i > \cdots > \mu_{\min(t, s)}$ for all $i$. Thus, $\mu_t$ is the unique zero eigenvalue, which corresponds to the desired eigenspace.
\end{proof}

We can also examine the kernel of the Laplacian of the space with $x_n$. Let $W[s,t]$ be the span of all $\alpha = x_n\wedge x_A \wedge y_B$.

\begin{prop}\label{prop: kernel for W}
For each $s,t$, the kernel of the Laplacian on the space $W[s,t]$ is the irreducible indexed by $2^{s}1^{t-s}$ if $t\geq s$ and $0$ otherwise.
\end{prop}

\begin{proof}
    Say $\alpha = x_n \wedge x_A \wedge y_B$. By Lemma \ref{lem: laplacian on alpha}, 
    \[\Lambda(\alpha) = (|A| - |B|)\alpha + x_n \wedge \Lambda(x_A \wedge y_B).\]
    Then kernel eigenspaces of $W[s, t]$ correspond to eigenspaces of $V[s, t]$ whose eigenvalues are $|B| - |A| = t - s$. By Theorem \ref{thm: lap-eigen}, the eigenvalues of $\Lambda$ on $V[s, t]$ are nonnegative, so we must have $t\geq s$. In this case, $\mu_s = t - s$ and $\mu_i > \mu_s$ for all $i < s$, so the kernel eigenspace is exactly the eigenspace indexed by $i = s$, namely irreducible indexed by $2^s1^{t-s}$.
\end{proof}

\begin{example}
    Let $s=3$ and $t=2$. Then $V[3,2] = \langle x_A\wedge y_B \rangle$ where $(A,B)$ are: 
    
    \begin{tabular}{|c |c |c |c |c|}\hline
        $(\{1,2,3\},\{4,5\})$ & $(\{1,2,4\},\{3,5\})$ & $(\{1,2,5\},\{3,4\})$ & $(\{1,3,4\},\{2,5\})$ & $(\{1,3,5\},\{2,4\})$\\\hline
         $(\{1,4,5\},\{2,3\})$ & $(\{2,3,4\},\{1,5\})$ & $(\{2,3,5\},\{1,4\})$ & $(\{2,4,5\},\{1,3\})$ & $(\{3,4,5\},\{1,2\})$\\\hline
    \end{tabular}

showing that the dimension is $10$. We have $V[3,2] = S^{1^5} \oplus S^{2,1^3}\oplus S^{2^2,1}$, where the dimensions are $1,4$ and $5$ respectively. We see that $\mu_2 = 2-\binom{3}{2} - \binom{2}{2} - C_{2^2,1} = 2-3-1 - (-2) = 0$.
\end{example}

\subsection{Kernel of the Laplacian}

We now combine the results of the section into a characterization of the kernel of the Laplacian. To avoid cumbersome notation involving $\otimes$ and induction, we (equivalently) investigate the Frobenius characteristic of the relevant symmetric group representations. $s_\lambda$ denotes the Schur function corresponding to the partition $\lambda$, and $\cdot$ is multiplication in the ring of symmetric functions. Relevant to this section are the following standard facts, which hold for all partitions $\lambda, \mu$:
\begin{itemize}
    \item $s_\lambda = \Frob(S^\lambda)$,
    \item $s_\lambda + s_\mu = \Frob(S^\lambda \oplus S^\mu)$, and
    \item $s_\lambda \cdot s_\mu = \Frob\left((S^\lambda \otimes S^\mu)|_{\ssym_{|\lambda|} \times \ssym_{|\mu|}}^{\ssym_{|\lambda| + |\mu|}}\right)$.
\end{itemize} For further information, we refer the interested reader to \parencite[Section IV]{Macdonald}. For a weak composition $(s, t, u, v)$ of $n-1$, define
\begin{align*}
    V[s, t, u] &= \Span\{x_A \wedge y_B \wedge x_U \wedge y_U \mid |A| = s, |B| = t, |U| = u\} \intertext{and} W[s, t, u] &= x_n \wedge V[s, t, u].
\end{align*}
It is straightforward that $V[s, t, u]$ and $W[s, t, u]$ are fixed spaces of $\Lambda$. Moreover, all possible $(s, t, u, v)$ exhaust $\bigwedge \mathcal{L}$.

\begin{corollary}\label{cor: V and W as S Module}
    For a weak composition $(s, t, u, v)$ of $n-1$, \[\Frob(\ker(\Lambda|_{V[s, t, u]})) \cong \begin{cases}
        
        s_{2^t1^{s-t}} \cdot s_{u} \cdot s_{v}, & s \geq t\\
        0, & s < t
    \end{cases}\]
    and
    \[\Frob(\ker(\Lambda|_{W[s, t, u]})) \cong \begin{cases}
        s_{2^s1^{t-s}}\cdot s_{u} \cdot s_{v}, & t \geq s\\
        0, & t < s
    \end{cases}\]
\end{corollary}

\begin{proof}
    It is straightforward that $\ker(\Lambda|_{V[s, t, u]}) \cong (M_1 \otimes M_2 \otimes M_3)|_{\ssym_{s + t} \times \ssym_{u} \times \ssym_v}^{\ssym_{n-1}}$, where $M_1$ is the $\ssym_{s+t}$ module structure of the $x_A \wedge y_B$ part, $M_2$ is the $\ssym_u$ structure of the $x_U \wedge y_U$ part, and $M_3$ is the $\ssym_v$ structure of $\{1\}$. The structure of $M_1$ is given by Propositions \ref{prop: kernel for V} and \ref{prop: kernel for W}, respectively. $M_2$ is the trivial representation because it's the simultaneous action of the sign representation on $x_U$ and $y_U$, and $M_3$ is definitionally trivial.
\end{proof}

Corollary \ref{cor: V and W as S Module} gives a characterization of the $\ssym_{n-1}$-module structure of $H_*(\mathcal{L}_G)$. 

\begin{theorem}\label{thm: frob}
    The graded Frobenius characteristic of $H_*(\mathcal{L}_G)$ is
    \begin{equation}\label{eq: frob}\Frob_z(H_*(\mathcal{L}_G)) = (1+z)\sum_{r + u + v = n-1}s_{1^{\ceil{r/2}}}\cdot s_{1^{\floor{r/2}}}\cdot s_u\cdot s_v\cdot z^{r + 2u}.\end{equation}
\end{theorem}

\begin{proof}
    Observe that every element of $V[s, t, u]$ is of rank $s + t + 2u$, and every element of $W[s,t,u]$ is of rank $s + t + 2u + 1$, where the extra $1$ comes from the inclusion of $x_n$. From Corollary \ref{cor: V and W as S Module}, we have
    \begin{align*}
    \Frob_z(H_*(\mathcal L_G)) &= \sum_{s + t + u + v = n-1} \Frob(\ker(\Lambda|_{V[s,t,u]})z^{s + t + 2u} + \Frob(\ker(\Lambda|_{W[s, t, u]}))z^{s+t+2u+1}\\
    &= \left(\sum_{\substack{s + t + u + v = n-1\\s \geq t}}s_{2^t1^{s-t}}\cdot s_{u}\cdot s_{v}\cdot z^{s + t + 2u}\right) + \left(\sum_{\substack{s + t + u + v = n-1\\s \leq t}} s_{2^s1^{t-s}} \cdot s_{u} \cdot s_{v}\cdot z^{s + t + 2u + 1}\right)\end{align*}

    If we fix $s + t = r$, the Littlewood-Richardson rule gives
    \[\sum_{\substack{s + t = r\\s \geq t}} s_{2^t1^{s-t}} = s_{1^{\ceil{r/2}}} \cdot s_{1^{\floor{r/2}}}\]
    and similarly for $s \leq t$. This gives
    \[\Frob_z(H_*(\mathcal{L}_G)) = \sum_{r + u + v = n-1}s_{1^{\ceil{r/2}}}\cdot s_{1^{\floor{r/2}}}\cdot s_u\cdot s_v\cdot (z^{r + 2u} + z^{r + 2u + 1})\]
    as desired.
\end{proof}

Theorem \ref{thm: frob} quickly gives the Betti numbers $b_m$ of $H_*(\mathcal{L}_G)$:

\begin{corollary}[\cite{ABGGLP}, Proposition 35]\label{cor: betti}
    The Betti number generating function of $H_*(\mathcal{L}_G)$ is
    \[B_{\mathcal L_G}(z) \coloneqq \sum_{m \geq 0} b_mz^m = (1+z)\sum_{r+u+v = n-1}\binom{n-1}{\ceil{r/2}, \floor{r/2}, u, v}z^{r + 2u}\]
\end{corollary}

\begin{proof}
Because the irreducible representations making up \eqref{eq: frob} are one-dimensional, each induced representation from \eqref{eq: frob} has dimension equal to the index of $\ssym_{\ceil{r/2}} \times \ssym_{\floor{r/2}} \times \ssym_{u} \times \ssym_{v}$ in $\ssym_{n-1}$, namely $\binom{n-1}{\ceil{r/2}, \floor{r/2}, u, v}$. 
\end{proof}

\begin{corollary}[\cite{ABGGLP}, Corollary 37] \label{cor: total betti}
    With notation as above, 
    \[B_{\mathcal L_G}(1) = \sum_{m \geq 0} b_m = \binom{2n}{n}.\]
\end{corollary}

\begin{proof}
    By Corollary \ref{cor: betti},
    \[\sum_{m \geq 0} b_m = 2\sum_{r+u+v = n-1}\binom{n-1}{\ceil{r/2}, \floor{r/2}, u, v}.\]
    If we decouple $\ceil{r/2}$ and $\floor{r/2}$ from each other, the multinomial theorem gives 
    \[f(a, b, c, d) \coloneqq (a + b + c + d)^{n-1} = \sum_{s + t + u + v = n-1} \binom{n-1}{s, t, u, v}a^sb^tc^ud^v.\]
    Restricting to $s = \ceil{r/2}$ and $t = \floor{r/2}$ for some $r$ is equivalent to specifying that $s - t \in \{0, 1\}$. Letting $s$ and $t$ run over all possible pairs such that $s - t \in \{0, 1\}$ is extracting the coefficients of $1$ and $a$ from $f(a, 1/a, 1, 1)$. Letting $[a^s]$ denote the operator that extracts the coefficient of $a^s$, we get
    \begin{align*}\sum_{r + u + v = n-1} \binom{n-1}{\ceil{r/2}, \floor{r/2}, u, v} &= ([1] + [a])(2 + a + 1/a)^{n-1} \\
    &= ([1] + [a])\frac{(1 + a)^{2n-2}}{a^{1-n}}\\
    &= ([a^{n-1}] + [a^n])(1 + a)^{2n-2}\\
    &= \binom{2n-2}{n-1} + \binom{2n-2}{n}\\
    &= \binom{2n-1}{n}.\end{align*}
    Twice the quantity $\binom{2n-1}{n}$ is $\binom{2n}{n}$.
\end{proof}

\section{Discussion and Open Questions}

\begin{figure}[h]\label{fig: dog bone}
\begin{tikzpicture}[
  v/.style={circle, fill=black, inner sep=1.8pt},
  every path/.style={line width=0.9pt, line cap=round}
]

\begin{scope}
  \node[v] (a) at (0,0) {};
  \node[v] (b) at (1.6,0) {};
  \node[v] (a1) at (-0.8,0.9) {};
  \node[v] (a2) at (-0.8,-0.9) {};
  \node[v] (b1) at (2.4,0.9) {};
  \node[v] (b2) at (2.4,-0.9) {};
  \draw (a1) -- (a) -- (a2);
  \draw (b1) -- (b) -- (b2);
  \draw (a) -- (b);
\end{scope}

\begin{scope}[xshift=6cm]
  \node[v] (c) at (0,0) {};
  \node[v] (m) at (1.6,0) {};
  \node[v] (d) at (3.2,0) {};
  \node[v] (c1) at (-0.8,0.9) {};
  \node[v] (c2) at (-0.8,-0.9) {};
  \node[v] (d1) at (4.0,0.9) {};
  \node[v] (d2) at (4.0,-0.9) {};
  \draw (c1) -- (c) -- (c2);
  \draw (d1) -- (d) -- (d2);
  \draw (c) -- (m) -- (d);
\end{scope}

\end{tikzpicture}\caption{Two non-spider graphs. The first is not granular, while the second is.}
\end{figure}
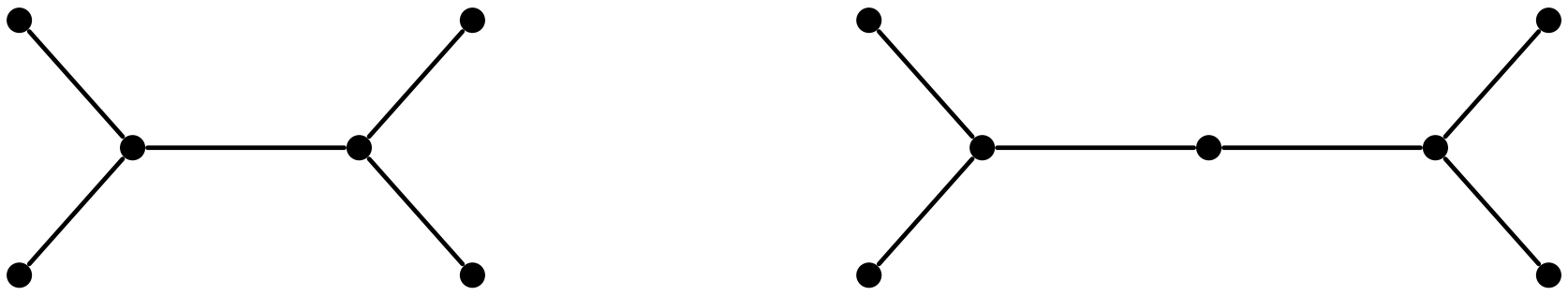

Upon seeing Theorem \ref{thm: concentrated homology}, it is tempting to think that spider graphs (or more generally forests of spider graphs) are the only granular trees (forests). Indeed, the ``dog bone graph'' on the left of Figure \ref{fig: dog bone} fails to be granular for $\mu = z_1z_2z_3z_4z_5z_6$. However, direct computation with Sage 10.6 shows that the graph on the right of Figure \ref{fig: dog bone} is granular. Further tested subdivisions fail granularity, and attaching a leaf at the central vertex of the second graph also fails granularity.

In Section \ref{sec: Path}, we use granularity and an Euler characteristic trick to compute the total homology of a path graph. This trick should work for any granular graph, leading naturally to the question:

\begin{problem}
    Which trees (and by extension forests) are granular?
\end{problem}

More generally,

\begin{problem}
    Which graphs are granular?
\end{problem}

In particular, the following has been confirmed up to 8 vertices:

\begin{conjecture}
    Cycles are granular.
\end{conjecture}

Granularity is clearly not a minor closed condition, but it seems probable that there is a small number of infinite families of granular graphs, and perhaps a finite number of exceptional graphs. 

Na\"ively generalizing this work's notion of weight to (2-step) nilpotent Lie algebras will not work even in the 2-step nilpotent case, since ``edges'' (central basis vectors) connect a genuine superposition of ``vertices'' (non-central basis vectors). This can be seen in the (infinite-dimensional) Lie algebra $\mathcal L = H \otimes \C[\Z]$, where $H$ denotes the Heisenberg Lie algebra. If $H$ is the span of $\{x, y, z\}$ with $[x, y] = z$, then basis vectors of $\mathcal L$ are $\{x_i, y_i, z_i\}_{i \in \Z}$ with $[x_i, y_j] = z_{i+j}$. Then the ``edge'' $z_k$ connects the ``vertices'' $x_i$ and $y_{k-i}$ for all $i \in \Z$. Here, there is no well-defined notion of weight for the ``edge'' $z_k$. However, weight decompositions are classical in Lie theory, so it's possible that the right definition will allow us to think of granularity for general nilpotent Lie algebras.

\section{Acknowledgements}

The authors used Sage 10.6 to generate examples and test hypotheses. Code is available upon request.

The authors used Claude Sonnet and Opus for literature searches, copy editing, and generating figures. The inspiration for turning multinomial coefficients into coefficient linear operators in Corollary \ref{cor: total betti} came from a use of Claude on a different problem, for a different project. The idea to realize $d^1 = c_*$ in the proof of Lemma \ref{lem: concentrated induction} was pointed out by Claude while proofreading, which greatly shortened the proof of the Lemma. All other proofs are entirely human.

\printbibliography

@article {DaniMainkar,
    AUTHOR = {Dani, S. G. and Mainkar, Meera G.},
     TITLE = {Anosov automorphisms on compact nilmanifolds associated with
              graphs},
   JOURNAL = {Trans. Amer. Math. Soc.},
  FJOURNAL = {Transactions of the American Mathematical Society},
    VOLUME = {357},
      YEAR = {2005},
    NUMBER = {6},
     PAGES = {2235--2251},
      ISSN = {0002-9947,1088-6850},
   MRCLASS = {22D40 (05C99 22E25 37D20)},
  MRNUMBER = {2140439},
MRREVIEWER = {Hamid-Reza\ Fana\"i},
       DOI = {10.1090/S0002-9947-04-03518-4},
       URL = {https://doi.org/10.1090/S0002-9947-04-03518-4},
}

@article {Scheun,
    AUTHOR = {Scheuneman, John},
     TITLE = {Two-step nilpotent {L}ie algebras},
   JOURNAL = {J. Algebra},
  FJOURNAL = {Journal of Algebra},
    VOLUME = {7},
      YEAR = {1967},
     PAGES = {152--159},
      ISSN = {0021-8693},
   MRCLASS = {17.30},
  MRNUMBER = {217134},
MRREVIEWER = {G.\ B.\ Seligman},
       DOI = {10.1016/0021-8693(67)90052-X},
       URL = {https://doi.org/10.1016/0021-8693(67)90052-X},
}

@article {ABGGLP,
    AUTHOR = {Aldi, Marco and Butler, Andrew and Gardiner, Jordan and
              Grandini, Daniele and Lichtenwalner, Monica and Pan, Kevin},
     TITLE = {On the cohomology of {L}ie algebras associated with graphs},
   JOURNAL = {J. Pure Appl. Algebra},
  FJOURNAL = {Journal of Pure and Applied Algebra},
    VOLUME = {229},
      YEAR = {2025},
    NUMBER = {1},
     PAGES = {Paper No. 107838, 15},
      ISSN = {0022-4049,1873-1376},
   MRCLASS = {17B56 (17B60)},
  MRNUMBER = {4830471},
MRREVIEWER = {Shaobin\ Tan},
       DOI = {10.1016/j.jpaa.2024.107838},
       URL = {https://doi.org/10.1016/j.jpaa.2024.107838},
}

@article {AGGHK,
    AUTHOR = {Aldi, Marco and Gabrielsen, Thor and Grandini, Daniele and
              Harris, Joy and Kelley, Kyle},
     TITLE = {Independence polynomials of 2-step nilpotent {L}ie algebras},
   JOURNAL = {J. Pure Appl. Algebra},
  FJOURNAL = {Journal of Pure and Applied Algebra},
    VOLUME = {230},
      YEAR = {2026},
    NUMBER = {7},
     PAGES = {Paper No. 108169, 12},
      ISSN = {0022-4049,1873-1376},
   MRCLASS = {17B56 (17B60)},
  MRNUMBER = {5072924},
       DOI = {10.1016/j.jpaa.2025.108169},
       URL = {https://doi.org/10.1016/j.jpaa.2025.108169},
}

@article {Sigg,
    AUTHOR = {Sigg, Stefan},
     TITLE = {Laplacian and homology of free two-step nilpotent {L}ie
              algebras},
   JOURNAL = {J. Algebra},
  FJOURNAL = {Journal of Algebra},
    VOLUME = {185},
      YEAR = {1996},
    NUMBER = {1},
     PAGES = {144--161},
      ISSN = {0021-8693,1090-266X},
   MRCLASS = {17B55 (17B30)},
  MRNUMBER = {1409979},
MRREVIEWER = {Rolf\ Farnsteiner},
       DOI = {10.1006/jabr.1996.0317},
       URL = {https://doi.org/10.1006/jabr.1996.0317},
}

@article {GKT,
    AUTHOR = {Grassberger, Johannes and King, Alastair and Tirao, Paulo},
     TITLE = {On the homology of free 2-step nilpotent {L}ie algebras},
   JOURNAL = {J. Algebra},
  FJOURNAL = {Journal of Algebra},
    VOLUME = {254},
      YEAR = {2002},
    NUMBER = {2},
     PAGES = {213--225},
      ISSN = {0021-8693,1090-266X},
   MRCLASS = {17B56 (17B30)},
  MRNUMBER = {1933866},
MRREVIEWER = {Joyce\ O'Halloran},
       DOI = {10.1016/S0021-8693(02)00090-X},
       URL = {https://doi.org/10.1016/S0021-8693(02)00090-X},
}

@article {CGS,
    AUTHOR = {Cagliero, Leandro and Guti\'errez Frez, Luis and Szechtman,
              Fernando},
     TITLE = {Free 2-step nilpotent {L}ie algebras and indecomposable
              representations},
   JOURNAL = {Comm. Algebra},
  FJOURNAL = {Communications in Algebra},
    VOLUME = {46},
      YEAR = {2018},
    NUMBER = {7},
     PAGES = {2990--3005},
      ISSN = {0092-7872,1532-4125},
   MRCLASS = {17B10 (17B30)},
  MRNUMBER = {3780839},
MRREVIEWER = {Ernest\ Stitzinger},
       DOI = {10.1080/00927872.2017.1404086},
       URL = {https://doi.org/10.1080/00927872.2017.1404086},
}

@book{Macdonald,
  title={Symmetric Functions and Hall Polynomials},
  author={Macdonald, I.G.},
  isbn={9780198504504},
  lccn={94027392},
  series={Oxford classic texts in the physical sciences},
  url={https://books.google.com/books?id=srv90XiUbZoC},
  year={1998},
  publisher={Clarendon Press}
}

@article{Srinivasan,
     author = {Srinivasan, Murali K.},
     title = {The perfect matching association scheme},
     journal = {Algebraic Combinatorics},
     pages = {559--591},
     year = {2020},
     publisher = {MathOA foundation},
     volume = {3},
     number = {3},
     doi = {10.5802/alco.104},
     zbl = {1441.05240},
     language = {en},
     url = {https://alco.centre-mersenne.org/articles/10.5802/alco.104/}
}

@book{EGHLSVY,
  title     = {Introduction to Representation Theory},
  author    = {Etingof, Pavel and Golberg, Oleg and Hensel, Sebastian and Liu, Tiankai and Schwendner, Alex and Vaintrob, Dmitry and Yudovina, Elena},
  series    = {Student Mathematical Library},
  volume    = {59},
  year      = {2011},
  publisher = {American Mathematical Society},
  isbn      = {978-0-8218-5351-1}
}

@article {kostant,
    AUTHOR = {Kostant, Bertram},
     TITLE = {Lie algebra cohomology and the generalized {B}orel-{W}eil
              theorem},
   JOURNAL = {Ann. of Math. (2)},
  FJOURNAL = {Annals of Mathematics. Second Series},
    VOLUME = {74},
      YEAR = {1961},
     PAGES = {329--387},
      ISSN = {0003-486X},
   MRCLASS = {22.60 (22.70)},
  MRNUMBER = {142696},
MRREVIEWER = {A.\ Borel},
       DOI = {10.2307/1970237},
       URL = {https://doi.org/10.2307/1970237},
}

@article{gottlieb1966certain,
  author  = {Gottlieb, Daniel H.},
  title   = {A certain class of incidence matrices},
  journal = {Proceedings of the American Mathematical Society},
  volume  = {17},
  number  = {6},
  pages   = {1233--1237},
  year    = {1966},
  doi     = {10.1090/S0002-9939-1966-0204305-9}
}

@misc{aldi2026,
      title={Poincar\'e polynomials of nilmanifolds associated with path graphs}, 
      author={Marco Aldi and Samuel Bevins and Eleftherios Chatzitheodoridis and Sergio Da Silva and Quincy Frias and Tomás Mejía Gómez},
      year={2026},
      eprint={2611.17014},
      archivePrefix={arXiv},
      primaryClass={math.AT},
      url={https://arxiv.org/abs/2611.17014}, 
}

\end{document}